\documentclass[11pt]{article}

\usepackage{amsmath,amssymb,amsthm}
\usepackage{graphicx}

\newcommand{\namedname}{}
\newtheorem*{namedx}{\namedname}
\newenvironment{named}[1]{\renewcommand{\namedname}{#1}\begin{namedx}}{\end{namedx}}
\newtheorem{proposition}{Proposition}[section]
\newtheorem{lemma}[proposition]{Lemma}
\newtheorem{corollary}[proposition]{Corollary}
\theoremstyle{definition}

\newtheorem{remark}[proposition]{Remark}
\newtheorem{example}[proposition]{Example}

\newcommand{\RR}{\mathbb{R}}
\newcommand{\CC}{\mathbb{C}}
\newcommand{\ZZ}{\mathbb{Z}}
\newcommand{\Mat}{\mathrm{Mat}}
\newcommand{\GL}{\mathrm{GL}}
\newcommand{\Cont}{\mathrm{Cont}}
\newcommand{\codim}{\operatorname{codim}}
\newcommand{\rank}{\operatorname{rank}}
\newcommand{\ord}{\operatorname{ord}}
\newcommand{\lct}{\operatorname{lct}}
\newcommand{\vol}{\operatorname{vol}}
\newcommand{\fa}{\mathfrak{a}}
\newcommand{\fb}{\mathfrak{b}}

\title{Arcs, varieties of complexes, and the learning coefficient of reduced-rank regression}
\author{Zachary Treisman}

\begin{document}
\maketitle

\begin{abstract}
The learning coefficient $\lambda$ of reduced-rank regression was computed by Aoyagi and
Watanabe through an explicit sequence of blow-ups; their answer has four cases, one of
which depends on a parity condition. We give a different proof, by counting arcs.
Stratifying matrix arcs by their Smith normal form reduces the computation of the
codimensions of the contact loci of the fiber ideal to the minimization of a quadratic
function over the integers, and the parity case is the case in which this quadratic has
two integer minimizers. A real version of the same computation, with singular values in
place of Smith exponents, gives $\lambda$ and its multiplicity directly. We extend the
computation to the local learning coefficient at every point of the true parameter set.
Since the minimum does not depend on the contact order, the learning coefficient is a
codimension: at every true parameter $w$, $2\lambda(w)$ equals the local codimension at
$w$ of the true parameter set $\{BA=C\}$. For $C=0$ this says that the log canonical
threshold of the variety of complexes equals its codimension, so its jet schemes have
the expected dimension. We also give a direct proof of the learning coefficient of three-layer linear
networks, and describe the difference between $2\lambda$ and the rank of the Hessian at
the minimum-norm solution as the excess of the Zariski tangent space over the dimension
of the true parameter set.
\end{abstract}


\section{Introduction}

In singular learning theory \cite{Wat09}, the learning coefficient $\lambda$ of a model
at a true parameter governs the asymptotics of the Bayesian free energy,
\[
F_n = n L_n(w_0) + \lambda \log n - (\mu-1)\log\log n + O_p(1),
\]
where $\mu$ is the multiplicity. Algebraically, $\lambda$ is a real log canonical
threshold: if $K(w)$ is the Kullback--Leibler divergence from the truth, then $-\lambda$
is the largest pole of the zeta function $\zeta(z)=\int K(w)^z\varphi(w)\,dw$ and $\mu$ is
its order. The local version at a single true parameter, the local learning
coefficient, is estimated in practice by sampling methods \cite{Lau23, Wat13}.

Closed forms for $\lambda$ are known only for a few model classes, and they are useful as
test cases for estimators. One of the main examples is reduced-rank regression (RRR),
the two-layer linear network $x\mapsto BAx$, for which Aoyagi and Watanabe
\cite{AW05} computed $\lambda$ by an explicit resolution of singularities. Their answer is
stated in four cases, the last of which depends on the parity of $M+N+H+r$.

In this paper we compute the same invariant by counting arcs. By the work of
Musta\c{t}\u{a} and Ein--Lazarsfeld--Musta\c{t}\u{a} \cite{Mus02, ELM04}, the log
canonical threshold of an ideal is determined by the codimensions of its contact loci,
the sets of arcs along which the ideal vanishes to a given order. For RRR these contact
loci admit a complete stratification by the Smith normal form of matrix arcs, and the
codimension of each stratum is a linear function of the Smith exponents. The
computation therefore reduces to a linear program over a unimodular simplex, and in the
end to minimizing a quadratic $g(k)$ over the integers $k=0,\dots,s$. The case
distinctions of \cite{AW05} correspond to the position of the minimizer, and the parity
case to the existence of two minimizers.

\subsection{Results}

Let $A\in\Mat_{H\times M}(\RR)$, $B\in\Mat_{N\times H}(\RR)$, and let $C$ be an $N\times M$
matrix of rank $r$. We consider
\[
K(A,B) = \|BA - C\|^2 ,
\]
which, for inputs with nondegenerate covariance, is comparable above and below to the
Kullback--Leibler divergence of RRR with Gaussian noise (Section~\ref{sec:background}).
Write $M'=M-r$, $N'=N-r$, $H'=H-r$. For nonnegative integers $m,n,h$ put
$s=\min(n,h)$ and
\[
g(k;m,n,h) = k^2 - k\,(m - |n-h|) + m s, \qquad k = 0,\dots,s,
\]
and let $g^*(m,n,h)=\min_k g(k;m,n,h)$ and $\theta(m,n,h)$ be the number of minimizers.
Since $g$ is a quadratic in $k$, $\theta\in\{1,2\}$.

\begin{named}{Theorem A}
The learning coefficient of $K$ at the minimum-norm true parameter is
\[
2\lambda = r(N+M-r) + g^*(M',N',H'),
\]
with multiplicity $\mu=\theta(M',N',H')$. This agrees with the formula of Aoyagi and
Watanabe \cite{AW05} in all cases. Moreover $\theta=2$ exactly when none of
$M+H<N+r$, $N+H<M+r$, $M+N<H+r$ holds and $M+N+H+r$ is odd.
\end{named}

The first term $r(N+M-r)$ is the rank of the Hessian of $K$ at the minimum-norm point.
We give two proofs of the formula. The first counts arcs over $\CC$ and computes the log
canonical threshold of the fiber ideal; it also shows that the contact locus
$\Cont^{\ge p}$ has exactly $\binom{p+\theta-1}{\theta-1}$ components of maximal
dimension. The second works directly with the real integral, using the singular value
decomposition in place of the Smith form, and gives $\lambda$ and $\mu$ without a
resolution and without comparing real and complex thresholds.

The same reduction applies at every true parameter, not only the minimum-norm one. Up to
the action of $\GL_M\times\GL_H\times\GL_N$, a point $w=(A,B)$ with $BA=C$ is determined by
$a=\rank A$ and $b=\rank B$.

\begin{named}{Theorem A$'$}
At a true parameter $w$ with $\rank A=a$ and $\rank B=b$, the local learning
coefficient is
\[
2\lambda(w) = NM - (N-b)(M-a) + g^*(M-a,\;N-b,\;H-a-b+r),
\]
with multiplicity $\theta(M-a,N-b,H-a-b+r)$. The first term is the rank of the Hessian of
$K$ at $w$. The minimum of $\lambda(w)$ over the true set is attained at the minimum-norm
points $a=b=r$.
\end{named}

Because $g^*$ does not depend on the contact order, the log canonical threshold equals a
codimension.

\begin{named}{Theorem B}
Let $Z=\{(A,B): BA=0\}\subset\Mat_{h\times m}\times\Mat_{n\times h}$ be the variety of
complexes and $\fb$ the ideal generated by the entries of $BA$. Then
\[
\lct(\fb) = \codim Z = g^*(m,n,h),
\]
equivalently $\dim J_q(Z) = (q+1)\dim Z$ for all $q\ge 0$. The real log canonical
threshold of $\fb$ also equals $\codim Z$.
\end{named}

Combined with the reduction behind Theorem A$'$, this says that the learning coefficient
of RRR is a codimension at every true parameter, not only at the origin of the variety
of complexes. For $w\in Z_C=\{BA=C\}$ write $\dim_wZ_C$ for the largest dimension of a
component of $Z_C$ through $w$, and $\codim_wZ_C=H(M+N)-\dim_wZ_C$.

\begin{named}{Corollary B$'$}
For every true parameter $w\in Z_C$,
\[
2\lambda(w)=\codim_wZ_C .
\]
In particular, at the minimum-norm points, where $\lambda(w)$ is smallest,
$2\lambda=\codim Z_C$.
\end{named}

The difference between $2\lambda$ and the Hessian rank has a simple description.

\begin{named}{Proposition C}
Let $Z_C=\{BA=C\}$ and let $w\in Z_C$. Then
\[
2\lambda(w) - \rank \nabla^2 K(w) = \dim T_w Z_C - \dim_w Z_C ,
\]
where $T_wZ_C$ is the Zariski tangent space of the scheme defined by the entries of
$BA-C$ and $\dim_w Z_C$ is the largest dimension of a component of $Z_C$ through $w$. At
the minimum-norm point this difference is $g^*(M',N',H')$; when $N'+H'\le M'$ it equals
$(H-r)(N-r)$.
\end{named}

So at the minimum-norm point, where several components of the true set meet, the
Hessian undercounts $2\lambda$, and the shortfall is a tangent excess rather than a
contribution from higher-order contact. At a generic point of the largest component the
Hessian rank equals $2\lambda$.

Finally, the method extends to three-layer linear networks.

\begin{named}{Theorem D}
Let $A_1\in\Mat_{d_1\times d_0}$, $A_2\in\Mat_{d_2\times d_1}$, $A_3\in\Mat_{d_3\times d_2}$,
let $\mathfrak{c}$ be the ideal of entries of $A_3A_2A_1$, and put $c_3=|d_3-d_2|$,
$c_1=|d_1-d_0|$, $s_3=\min(d_3,d_2)$, $s_1=\min(d_1,d_0)$. Then
\[
\lct(\mathfrak{c}) = \codim\{A_3A_2A_1=0\} = \mathcal{C},
\]
where
\[
\mathcal{C} = \min_{\substack{0\le a\le s_3\\ 0\le b\le s_1}}
a(c_3+a) + b(c_1+b) + (s_3-a)(s_1-b),
\]
and the learning coefficient of $\|A_3A_2A_1\|^2$ at the origin is $\mathcal{C}/2$.
\end{named}

The number $\mathcal{C}$ is the codimension computed by Pepin Lehalleur and Rim\'anyi
\cite{PLR24}, who obtain $\lambda=\mathcal{C}/2$ by comparison with Aoyagi's formula for
deep linear networks \cite{Ao24}. The argument here gives it at depth three directly.
We do not determine the multiplicity at depth three, and depth four and higher remain
open (Section~\ref{sec:depth3}).

\subsection{Related work}

Aoyagi and Watanabe \cite{AW05} computed $\lambda$ for RRR by blow-ups. Aoyagi
\cite{Ao24, Ao25} extended the computation to deep linear networks. Pepin Lehalleur and
Rim\'anyi \cite{PLR24} computed the codimension and the number of top-dimensional
components of the fibers of the multiplication map of deep linear networks using quiver
representations, and Koncki and Rim\'anyi \cite{KR25} described the maximal-dimensional
components of the variety of sequences of matrices whose product is zero. Lin \cite{Lin17} introduced the real log canonical threshold of an
ideal and proved that it computes $2\lambda$ (Section~\ref{sec:background}). Jet schemes
and arcs of determinantal varieties were studied by Yuen \cite{Yue07} and Docampo
\cite{Doc13}. Drton et al.\ \cite{Drt25} computed learning coefficients for factor
analysis, where quartic directions contribute $1/4$ each, as for the symmetric
factorization of Proposition~\ref{prop:sym}.

Independently, a candidate solution to an open problem posed on the
MAIS problem list (problem O70) gives the local learning coefficient of RRR at every
factorization, with multiplicity, by a computation with the Laguerre ensemble and an
order polytope \cite{MAIS}. Under our reading of its notation its formula agrees with
Theorem~A$'$, and its method is close to the real (singular-value) argument
of Section~\ref{sec:real}.

\subsection{Verification and formalization}

All closed forms in this paper were checked numerically against independent
computations; the ranges are listed in Section~\ref{sec:computations}. The combinatorial
parts of the arguments (the integer program of Theorem~A and its agreement
with \cite{AW05}, including multiplicity; the minimum in Theorem~A$'$; the
count of top-dimensional strata; the real cost function of Section~\ref{sec:real}; and
the integrality of the depth-three linear program) are formalized in Lean~4 with
Mathlib. The geometric reductions to these statements are not formalized. Code, data
and the formalization are available at \cite{repo}.

\section{Background}\label{sec:background}

\subsection{Learning coefficients and real log canonical thresholds}

Let $K\ge 0$ be a real analytic function on an open set $W\subset\RR^D$ and $w\in W$ a
zero of $K$. For a small compact neighborhood $U$ of $w$, the function
$\zeta_U(z)=\int_U K(v)^z\,dv$ is holomorphic for $\operatorname{Re} z>0$ and extends to a
meromorphic function on $\CC$ whose poles are negative rational numbers \cite{Wat09}. The
largest pole is $-\lambda(w)$ and its order is the multiplicity $\mu(w)$; for $U$ small
enough these do not depend on $U$. They can be read from the volume function
\[
V(\delta)=\vol\{v\in U: K(v)\le\delta\},
\]
which satisfies $V(\delta) = c\,\delta^{\lambda}(\log 1/\delta)^{\mu-1}(1+o(1))$ as
$\delta\to 0$ with $c>0$ \cite[Thm.~4.1]{Wat09}. 
In particular, if $V(\delta)$ is bounded above and below by constant multiples of
$\delta^{a}(\log 1/\delta)^{b}$, then $\lambda=a$ and $\mu=b+1$.

Replacing $K$ by a function $K'$ with $c_1K\le K'\le c_2K$ near $w$ does not change
$\lambda$ or $\mu$. If $K=K_1(y)+K_2(z)$ in disjoint sets of local coordinates, then
$\lambda=\lambda_1+\lambda_2$ and $\mu=\mu_1+\mu_2-1$. A quadratic form of rank $c$ in $c$ of
the coordinates contributes $\lambda=c/2$, $\mu=1$.

For RRR with inputs $x$ of covariance $\Sigma\succ 0$ and Gaussian output noise, the
Kullback--Leibler divergence is a positive multiple of
$\operatorname{tr}((BA-C)\Sigma(BA-C)^T)$, which lies between constant multiples of
$\|BA-C\|^2$. We therefore work with $K=\|BA-C\|^2$ throughout.

Following Lin \cite{Lin17}, for an ideal $\fa=(f_1,\dots,f_k)$ of real analytic functions
at $w$, define $\mathrm{RLCT}_\RR(\fa)=2\lambda(\sum f_i^2)$. This does not depend on the
choice of generators, and if $K$ is comparable to $\sum f_i^2$ then
$2\lambda(K)=\mathrm{RLCT}_\RR(\fa)$ \cite[Thm.~1.2]{Lin17}. For RRR the fiber ideal is
generated by the entries of $BA-C$, and $K$ is exactly the sum of their squares.

\subsection{Complex log canonical thresholds and jet schemes}

For an ideal $\fa$ on a smooth complex variety $X$, let $\lct(\fa)$ denote its log
canonical threshold. Let $J_q(X)$ be the space of jets $\gamma:\operatorname{Spec}
\CC[t]/(t^{q+1})\to X$, and for $p\ge 1$ let
\[
\Cont^{\ge p}(\fa) = \{\gamma\in J_{p-1}(X) : \ord_\gamma\fa\ge p\}.
\]
If $Y$ is the subscheme defined by $\fa$, then $\Cont^{\ge p}(\fa)=J_{p-1}(Y)$. By
\cite{Mus02, ELM04},
\[
\lct(\fa) = \min_{p\ge 1}\frac{\codim(\Cont^{\ge p}(\fa), J_{p-1}(X))}{p}.
\]
Taking $p=1$ gives $\lct(\fa)\le\codim Y$; equality holds if and only if
$\dim J_{q}(Y)=(q+1)\dim Y$ for all $q$.

For an ideal generated by real polynomials, the real threshold is at least the complex
one: $\mathrm{RLCT}_\RR(\fa)\ge\lct(\fa)$. To see this, take a principalization
$\pi:Y\to X$ of $\fa$ defined over $\RR$, so that $\pi^{-1}\fa\cdot\mathcal O_Y=\mathcal
O_Y(-\sum_ja_jE_j)$ and $K_{Y/X}=\sum_jk_jE_j$ with $\sum_jE_j$ a simple normal crossings
divisor. Then $\lct(\fa)$ at $w$ is the minimum of $(k_j+1)/a_j$ over the $E_j$ meeting
$\pi^{-1}(w)$. Near a real point of $Y$, in coordinates $u$ adapted to the $E_j$, we have
$\pi^*f_i=u^{a}g_i$ with $u^a$ a monomial and the $g_i$ generating the unit ideal, so
$\pi^*\sum_if_i^2=u^{2a}G$ with $G=\sum_ig_i^2>0$, and the Jacobian is $|u^k|$ times a unit.
Since $\pi$ restricts to a proper map $Y(\RR)\to X(\RR)$ that is an isomorphism off a set
of measure zero, the integral $\int(\sum f_i^2)^z\,dx$ near $w$ is then a finite sum of
integrals of $|u|^{2az+k}$
times positive smooth functions, so $\mathrm{RLCT}_\RR(\fa)$ is the minimum of
$(k_j+1)/a_j$ over the $E_j$ with $a_j>0$ that have real points in $\pi^{-1}(w)$; there is
no cancellation because the integrands are positive. These are among the divisors over
which $\lct(\fa)$ is minimized, which gives the inequality. For a single function the
comparison of real and complex thresholds is studied in \cite{Sai07}.
The inequality can be strict (Example~\ref{ex:cone}). In the other direction we use the
following elementary bound.

\begin{lemma}\label{lem:upper}
Let $\fa=(f_1,\dots,f_k)$ be real analytic near $w$, and let $S$ be a $C^1$ submanifold of
codimension $c$ on which all $f_i$ vanish, with $w$ in the closure of $S$. Then
$\mathrm{RLCT}_\RR(\fa)\le c$ at $w$.
\end{lemma}

\begin{proof}
Let $U$ be a small closed ball around $w$, and let $L$ bound the derivatives of the $f_i$
on $U$. Choose a point of $S$ in the interior of $U$ and a compact embedded patch
$S_0\subset S$ around it, the closure of a small coordinate disk, so small that
$T_\rho=\{v:\operatorname{dist}(v,S_0)\le\rho\}$ lies in $U$ for $\rho\le\rho_0$. For
$v\in T_\rho$, a nearest point $\pi(v)\in S_0$ exists because $S_0$ is compact, the segment
from $\pi(v)$ to $v$ lies in the ball $U$, and $f_i(\pi(v))=0$. By the mean value theorem
$|f_i(v)|\le L\,|v-\pi(v)|=L\operatorname{dist}(v,S_0)$. No condition on the order of
vanishing is needed. Hence $\{\sum f_i^2\le kL^2\rho^2\}\cap U\supseteq T_\rho$. The set
$T_\rho$ contains the normal disks of radius $\rho$ over a smaller patch of $S_0$, so its
volume is at least a constant times $\rho^c$. Hence $V(\delta)\ge c'\delta^{c/2}$ for
$K=\sum f_i^2$, and $\lambda(K)\le c/2$.
\end{proof}

\subsection{Smith normal form of matrix arcs}

Let $R$ be $\CC[[t]]$, $\RR[[t]]$, or one of their truncations $R_p=\Bbbk[t]/(t^p)$ with $\Bbbk=\CC$ or $\RR$. Every
$n\times h$ matrix $B$ over $R$ can be written $B=g_1Dg_2$ with $g_1\in\GL_n(R)$, $g_2\in\GL_h(R)$
and $D$ diagonal with entries $t^{l_1},\dots,t^{l_s}$, $l_1\ge\dots\ge l_s$, $s=\min(n,h)$.
Over $R_p$ we write $x_i=\min(l_i,p)\in\{0,\dots,p\}$, where $x_i=p$ means that the
$i$-th invariant factor is zero. The truncated exponents $x$ determine the orbit of $B$
under $\GL_n(R_p)\times\GL_h(R_p)$. With $d=|n-h|$ and $w_i=d+2i-1$, the codimension of
this orbit in $\Mat_{n\times h}(R_p)$ is
\begin{equation}\label{eq:orbitcodim}
\sum_{i=1}^s x_i w_i .
\end{equation}
This is the orbit-codimension formula for determinantal arcs \cite{Doc13}; a short proof
is given in Appendix~\ref{app:orbit}.

\subsection{The variety of complexes}

The variety $Z=\{(A,B):BA=0\}$, with $A$ an $h\times m$ and $B$ an $n\times h$ matrix, is a
variety of complexes \cite{Kem75, DCS81}. Its irreducible components are the closures of
the sets $\{\rank A=\alpha,\ \rank B=\beta\}$ for the maximal pairs $(\alpha,\beta)$ with
$\alpha\le\min(m,h)$, $\beta\le\min(n,h)$ and $\alpha+\beta\le h$. The ideal generated
by the entries of $BA$ is radical \cite{DCS81, MS83}.

\section{Reduction to the variety of complexes}\label{sec:reduction}

\begin{lemma}\label{lem:reduction}
Let $w^*=(A^*,B^*)$ with $B^*A^*=C$, $\rank C=r$, $\rank A^*=a$, $\rank B^*=b$, and put
$H^\circ=H-a-b+r$ and $c=NM-(N-b)(M-a)$. There are real analytic local coordinates at
$w^*$ of the form $(y,u,B^\circ,A^\circ)$, with $y\in\RR^c$,
$B^\circ\in\Mat_{(N-b)\times H^\circ}$, $A^\circ\in\Mat_{H^\circ\times(M-a)}$ and $u$ the
remaining coordinates, such that $w^*$ is the origin and the ideal generated by the
entries of $BA-C$ equals
\[
(y_1,\dots,y_c) + (\text{entries of } B^\circ A^\circ).
\]
\end{lemma}

\begin{proof}
\emph{Normal form.} The group $\GL_M\times\GL_H\times\GL_N$ acts on triples $(A,B,C)$ by
$(A,B,C)\mapsto(g_HAg_M^{-1},\,g_NBg_H^{-1},\,g_NCg_M^{-1})$. On the parameter space this
is a linear change of coordinates, which preserves the fiber ideal up to the
corresponding change of $C$, so we may choose bases. Decompose
\[
M=M_1\oplus M_2\oplus M_3,\quad H=H_1\oplus H_2\oplus H_3\oplus H_4,\quad
N=N_1\oplus N_2\oplus N_3
\]
with dimensions $(r,\,a-r,\,M-a)$, $(r,\,a-r,\,b-r,\,H^\circ)$ and $(r,\,b-r,\,N-b)$ as
follows. Let $H_2=\operatorname{im}A^*\cap\ker B^*$, which has dimension $a-r$ because
$B^*$ maps $\operatorname{im}A^*$ onto $\operatorname{im}C$. Choose $H_1$ complementary
to $H_2$ in $\operatorname{im}A^*$, $H_4$ complementary to $H_2$ in $\ker B^*$, and $H_3$
complementary to $\operatorname{im}A^*+\ker B^*$. Let $M_3=\ker A^*$ and choose
$M_1,M_2$ mapping isomorphically onto $H_1,H_2$. Let $N_1=B^*(H_1)=\operatorname{im}C$,
$N_2=B^*(H_3)$, and $N_3$ a complement. Choosing compatible bases, $A^*$ is the identity
$M_1\to H_1$, $M_2\to H_2$ and zero on $M_3$; $B^*$ is the identity $H_1\to N_1$,
$H_3\to N_2$ and zero on $H_2\oplus H_4$; and $C$ is the identity $M_1\to N_1$ and zero
elsewhere. In quiver terms, $(A^*,B^*)$ is a representation of the quiver
$M\to H\to N$ decomposed into interval modules.

Write $A=A^*+X$ and $B=B^*+Y$, and denote blocks by subscripts. Each step below
replaces a block of coordinates by itself minus a real analytic function of the other
coordinates, or multiplies a block of equations by a matrix that is invertible near
$w^*$. Both operations preserve the ideal.

\emph{Step 1: columns of $A$ on $M_1\oplus M_2$.} Let $A_I$ be the restriction of $A$
to $M_1\oplus M_2$, and $P$ and $Q$ its rows in $H_1\oplus H_2$ and in $H_3\oplus H_4$.
Then $P$ is invertible near $w^*$. Write $B=[B_{12}\;B_{34}]$ by columns. The equations
$BA_I=C_I$ read $B_{12}P+B_{34}Q=C_I$. The new coordinates
$y^{(1)}=B_{12}-(C_I-B_{34}Q)P^{-1}$ satisfy $BA_I-C_I=y^{(1)}P$, so these $Na$
equations generate the same ideal as the entries of $y^{(1)}$, which are $Na$ of the
coordinates $y$.

\emph{Step 2: columns of $A$ on $M_3$.} Let $X_{12}$ and $X_{34}$ be the rows of
$A|_{M_3}$ in $H_1\oplus H_2$ and in $H_3\oplus H_4$. Since $C|_{M_3}=0$, the remaining
equations are $B_{12}X_{12}+B_{34}X_{34}=0$. Modulo $(y^{(1)})$ this becomes
\[
C_IP^{-1}X_{12} + B_{34}\,(X_{34}-QP^{-1}X_{12}) = 0 .
\]
Replace $X_{34}$ by $Z=X_{34}-QP^{-1}X_{12}$ and $X_{12}$ by $W=P^{-1}X_{12}$, and write
$W=(W_1,W_2)$ by rows, indexed by $M_1$ and $M_2$ (note that $P^{-1}$ maps
$H_1\oplus H_2$ to $M_1\oplus M_2$). Since $C_I$ is the identity $M_1\to N_1$, the
rows in $N_1$ read $W_1+(B_{34})_{N_1}Z=0$; replacing $W_1$ by the left-hand side gives
$r(M-a)$ further coordinates of $y$. The rows in $N_2\oplus N_3$ read $\tilde B Z=0$,
where $\tilde B$ is the $(N-r)\times(H-a)$ block of $B_{34}$ in rows $N_2\oplus N_3$. The
block $W_2$ no longer appears, and its $(a-r)(M-a)$ entries become part of $u$.

\emph{Step 3: the residual.} At $w^*$, $\tilde B$ is the identity $H_3\to N_2$ and zero
elsewhere. Write $\tilde B=\begin{pmatrix}\tilde B_{23}&\tilde B_{24}\\ \tilde B_{33}&\tilde
B_{34}\end{pmatrix}$ in rows $N_2,N_3$ and columns $H_3,H_4$, and $Z=(Z_3,Z_4)$ by rows.
Then $\tilde B_{23}$ is invertible near $w^*$. The rows in $N_2$ read
$\tilde B_{23}Z_3+\tilde B_{24}Z_4=0$, which gives $(b-r)(M-a)$ further coordinates of
$y$, namely $Z_3+\tilde B_{23}^{-1}\tilde B_{24}Z_4$. Modulo these, the rows in $N_3$ read
\[
(\tilde B_{34}-\tilde B_{33}\tilde B_{23}^{-1}\tilde B_{24})\,Z_4 = 0 .
\]
Put $B^\circ=\tilde B_{34}-\tilde B_{33}\tilde B_{23}^{-1}\tilde B_{24}$, an
$(N-b)\times H^\circ$ matrix, and $A^\circ=Z_4$, an $H^\circ\times(M-a)$ matrix. Both
vanish at $w^*$ and both are coordinates.

\emph{Count.} The coordinates $y$ number $Na+r(M-a)+(b-r)(M-a)=Na+b(M-a)=NM-(N-b)(M-a)$.
\end{proof}

\begin{remark}
In the coordinates of Lemma~\ref{lem:reduction} the generators of the ideal are the
$y_i$, which vanish to first order at $w^*$, and the entries of $B^\circ A^\circ$, which
vanish to second order. Hence the Jacobian of $BA-C$ at $w^*$ has rank $c$, and since
$\nabla^2K(w^*)=2J^TJ$ at a zero of $K$, $\rank\nabla^2K(w^*)=c$.
\end{remark}

\begin{corollary}\label{cor:reduction}
At $w^*$,
\[
2\lambda(w^*) = NM-(N-b)(M-a) + \mathrm{RLCT}_\RR(\fb^\circ),
\qquad \mu(w^*)=\mu(\fb^\circ),
\]
where $\fb^\circ$ is the ideal of entries of $B^\circ A^\circ$ at the origin of
$\Mat_{(N-b)\times H^\circ}\times\Mat_{H^\circ\times(M-a)}$. The same holds for the
complex log canonical threshold of the fiber ideal.
\end{corollary}

\begin{proof}
By Lemma~\ref{lem:reduction}, $K$ is comparable near $w^*$ to
$|y|^2+\|B^\circ A^\circ\|^2$ in disjoint coordinates (the coordinates $u$ do not
appear). Apply the rules of Section~\ref{sec:background}. The change of coordinates is
real analytic, so its Jacobian is bounded above and below near $w^*$. For the complex
threshold, the same coordinate change is complex analytic and $\lct$ is additive for
ideals in disjoint variables.
\end{proof}

At the minimum-norm point $a=b=r$, Corollary~\ref{cor:reduction} reduces
Theorem~A to the variety of complexes at the origin with dimensions
$(M',N',H')$. For general $(a,b)$ it reduces Theorem~A$'$ to the same problem
with dimensions $(M-a,N-b,H^\circ)$.

\section{Counting arcs}\label{sec:arcs}

Throughout this section $\fb$ is the ideal of entries of $BA$, with $B$ an $n\times h$
and $A$ an $h\times m$ matrix, $s=\min(n,h)$, $d=|n-h|$, $w_i=d+2i-1$, and $g(k)=g(k;m,n,h)$,
$g^*=\min_kg(k)$, $\theta$ the number of minimizers.

\subsection{Strata of the contact loci}

For $p\ge1$ and $x\in\ZZ^s$ with $p\ge x_1\ge\dots\ge x_s\ge 0$, let
\[
S_x=\{(B,A)\in\Cont^{\ge p}(\fb) : \text{the truncated Smith exponents of } B \text{ are } x\}.
\]

\begin{lemma}\label{lem:stratum}
$S_x$ is irreducible and locally closed in $J_{p-1}$, of codimension
\[
F_p(x)=\sum_{i=1}^s x_iw_i + m\sum_{i=1}^s(p-x_i).
\]
\end{lemma}

\begin{proof}
The set of $B$ with truncated exponents $x$ is an orbit of the connected group
$\GL_n(R_p)\times\GL_h(R_p)$, hence irreducible and locally closed, of codimension
$\sum x_iw_i$ by \eqref{eq:orbitcodim}. Fix such a $B=g_1Dg_2$. Then $BA\equiv0\bmod t^p$ if
and only if $D(g_2A)\equiv 0$, that is, row $i$ of $g_2A$ is divisible by $t^{p-x_i}$ for
$i\le s$, with no condition on rows $i>s$. Since $A\mapsto g_2A$ is a linear automorphism
of $\Mat_{h\times m}(R_p)$, this is a linear subspace of codimension $m\sum_i(p-x_i)$, the
same for all $B$ in the orbit. So $S_x$ is a vector bundle over the orbit, and the
codimensions add.
\end{proof}

Since every matrix over $R_p$ has a Smith form, $\Cont^{\ge p}(\fb)$ is the disjoint
union of the finitely many $S_x$.

\subsection{The unimodular simplex}

The truncated exponents range over the lattice points of $pP_1$, where
\[
P_1=\{x\in\RR^s: 1\ge x_1\ge\dots\ge x_s\ge 0\}
\]
is a simplex with vertices $v_k=(1^k,0^{s-k})$, $k=0,\dots,s$. Its edge vectors
$v_k-v_{k-1}=e_k$ form a basis of $\ZZ^s$, so $P_1$ is unimodular. In barycentric
coordinates
\[
y_0=p-x_1,\qquad y_k=x_k-x_{k+1}\ (1\le k<s),\qquad y_s=x_s,
\]
the lattice points of $pP_1$ correspond bijectively to $y\in\ZZ_{\ge0}^{s+1}$ with
$\sum_ky_k=p$. Since $F_p$ is linear in $(p,x)$ and
\[
F_1(v_k)=\sum_{i\le k}w_i+m(s-k)=k^2+kd+m(s-k)=g(k),
\]
we have
\begin{equation}\label{eq:Fbary}
F_p(x)=\sum_{k=0}^s y_k\,g(k).
\end{equation}

\begin{proposition}\label{prop:components}
$\codim\Cont^{\ge p}(\fb)=p\,g^*$ for every $p\ge1$. The irreducible components of
$\Cont^{\ge p}(\fb)$ of this codimension are the closures of the strata $S_x$ whose
barycentric coordinates are supported on $\{k: g(k)=g^*\}$, and there are
$\binom{p+\theta-1}{\theta-1}$ of them.
\end{proposition}

\begin{proof}
By \eqref{eq:Fbary}, $F_p(x)\ge p\,g^*$, with equality if and only if $y_k=0$ whenever
$g(k)>g^*$. The strata are disjoint, irreducible and locally closed, so the strata of
minimal codimension have distinct closures, none of which is contained in the closure
of another; these closures are the components of that codimension. The number of
compositions of $p$ into $\theta$ nonnegative parts is $\binom{p+\theta-1}{\theta-1}$.
\end{proof}

So there is one top-dimensional component for every $p$ when $\theta=1$, and $p+1$ in the
parity case $\theta=2$.

\begin{proof}[Proof of Theorem~B]
By Proposition~\ref{prop:components} and the contact-locus formula,
$\lct(\fb)=\min_p p\,g^*/p=g^*$. Since $\Cont^{\ge1}(\fb)=Z$, also $\codim Z=g^*$, and
$\codim J_{p-1}(Z)=p\,g^*$ for every $p$, which is the statement about jet schemes. The
real statement follows from Proposition~\ref{prop:real} below, since the real points of
each stratum $\{\rank A=\alpha,\rank B=\beta\}$ are Zariski dense in it, so the real
zero set has the same codimension $g^*$.
\end{proof}

\begin{lemma}\label{lem:strata}
For $\alpha\le\min(m,h)$ and $\beta\le\min(n,h-\alpha)$, the set
$Z_{\alpha,\beta}=\{(A,B)\in Z:\rank A=\alpha,\ \rank B=\beta\}$ is irreducible, of
codimension
\[
\kappa(\alpha,\beta;m,n,h)=hm+nh-\alpha(h+m-\alpha)-\beta(h-\alpha+n-\beta)
\]
in $\Mat_{h\times m}\times\Mat_{n\times h}$, and $Z$ is the disjoint union of these sets.
Consequently $g^*(m,n,h)=\min_{\alpha,\beta}\kappa(\alpha,\beta;m,n,h)$.
\end{lemma}

\begin{proof}
The matrices $A$ of rank $\alpha$ form an irreducible variety of dimension
$\alpha(h+m-\alpha)$. Given $A$, the condition $BA=0$ says that $B$ factors through
$\Bbbk^h/\operatorname{im}A$, of dimension $h-\alpha$, and the maps from it to $\Bbbk^n$ of
rank $\beta$ form an irreducible variety of dimension $\beta(h-\alpha+n-\beta)$. So
$Z_{\alpha,\beta}$ is a fiber bundle with irreducible base and fibers. The last statement
follows from $\codim Z=g^*$ (Theorem~B).
\end{proof}

\begin{remark}\label{rem:lci}
The irreducible components of $Z$ are normal and Cohen--Macaulay and have rational
singularities \cite{Kem75, DCS81}. This alone does not explain $\lct=\codim$, which fails
for other varieties with rational singularities. For example, for the variety of
$n\times n$ matrices of rank at most $1$, $\lct=n^2/2$ \cite{Joh03}, which is smaller
than the codimension $(n-1)^2$ when $n\ge4$, although determinantal varieties have
rational singularities.
Known criteria for $\lct=\codim$ are formulated for local complete intersections
\cite{Mus02}, and $Z$ is in general neither irreducible nor, as far as we know, a local
complete intersection.
\end{remark}

\subsection{The four cases}

The function $g(k)=k^2-k(m-d)+ms$ is a convex quadratic with real minimizer
$k_0=(m-d)/2$. Its integer minimizer on $\{0,\dots,s\}$ is $k=0$ if $m\le d$, $k=s$ if
$m-d\ge 2s$, and otherwise $\lfloor k_0\rfloor$ or $\lceil k_0\rceil$; there are two
minimizers exactly when $m-d$ is odd and $0<k_0<s$. Translating back with
$(m,n,h)=(M',N',H')$ gives the following, which we compare with \cite{AW05}.

\begin{proposition}\label{prop:aw}
With $(m,n,h)=(M',N',H')$, the quantity $r(N+M-r)+g^*$ equals
\[
2\lambda=\begin{cases}
HM-Hr+Nr & \text{if } M+H<N+r,\\
HN-Hr+Mr & \text{if } N+H<M+r,\\
MN & \text{if } M+N<H+r,\\
\tfrac14(Q+\epsilon) & \text{otherwise},
\end{cases}
\]
where $Q=-(H+r)^2-M^2-N^2+2(H+r)(M+N)+2MN$ and $\epsilon=1$ if $M+N+H+r$ is odd and
$0$ otherwise. In the last case with
$M+N+H+r$ odd, $g$ has two minimizers; in all other cases it has one.
\end{proposition}

\begin{figure}
\centering
\includegraphics[width=\textwidth]{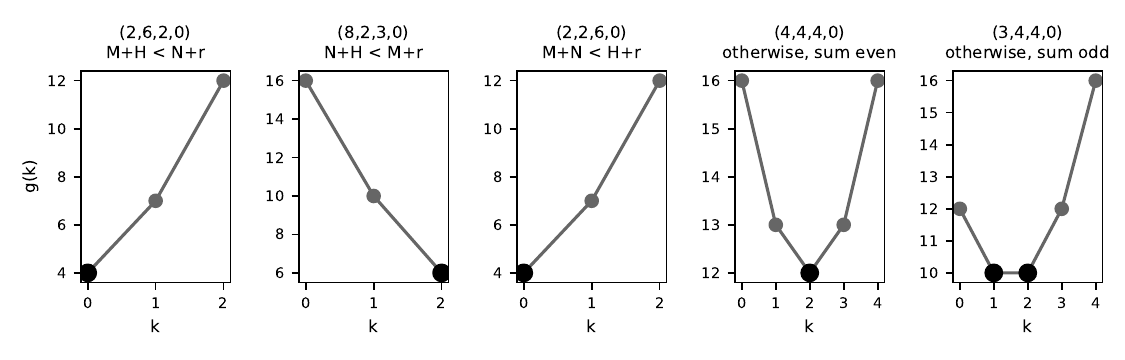}
\caption{The function $g(k;M',N',H')$ for one cell in each case of
Proposition~\ref{prop:aw}, with the minimizers marked. Panels are labelled by
$(M,N,H,r)$ and by the case.}
\label{fig:gk}
\end{figure}

This is the formula of \cite{AW05}. The number of minimizers agrees with the pole
order in Aoyagi's restatement of the result \cite{Ao25} (Section~\ref{sec:computations}).
The proof is a direct case analysis; it is formalized in the accompanying Lean files
(\texttt{awTwoLambda\_eq} and \texttt{theta\_eq\_awTheta}), and Figure~\ref{fig:gk} shows
one example in each case.

\subsection{The real integral}\label{sec:real}

Proposition~\ref{prop:components} computes the complex threshold. We now compute the
real one, with multiplicity, by the same linear program.

\begin{proposition}\label{prop:real}
Let $U$ be a small ball around the origin in $\Mat_{n\times h}(\RR)\times\Mat_{h\times
m}(\RR)$ and $V(\delta)=\vol\{(B,A)\in U:\|BA\|^2\le\delta\}$. Then
\[
V(\delta)\asymp\delta^{g^*/2}(\log 1/\delta)^{\theta-1}\qquad(\delta\to0).
\]
Consequently $\mathrm{RLCT}_\RR(\fb)=g^*$, and the multiplicity $\mu$ is $\theta$.
\end{proposition}

\begin{proof}
Write $\varepsilon=\sqrt\delta$ and $\tau=\log(1/\varepsilon)$. All comparisons are up to
constants independent of $\delta$. We may replace $U$ by a product of balls in $B$ and
$A$.

\emph{Step 1.} Write $B=U_1\operatorname{diag}(\sigma)V_1^T$ with
$\sigma_1\ge\dots\ge\sigma_s\ge0$. Lebesgue measure on $\Mat_{n\times h}(\RR)$ is, up to
a constant,
\[
\prod_i\sigma_i^{d}\prod_{i<j}(\sigma_i^2-\sigma_j^2)\,d\sigma\,dU_1\,dV_1
\]
(the real Laguerre ensemble; see \cite[Thm.~3.2.17]{Mui82}).

\emph{Step 2.} Since $V_1$ is orthogonal, $\|BA\|^2=\sum_{i\le s}\sigma_i^2\|a_i\|^2$, where
$a_i$ is row $i$ of $V_1^TA$; the rows $i>s$ are unconstrained. The volume of the set of
$A$ in a ball with $\|BA\|\le\varepsilon$ is therefore comparable to
$\prod_{i\le s}\min(1,\varepsilon/\sigma_i)^m$, since that set contains the product of
the sets $\{\sigma_i\|a_i\|\le\varepsilon/\sqrt s\}$ and is contained in the product of
the sets $\{\sigma_i\|a_i\|\le\varepsilon\}$.

\emph{Step 3.} By Steps 1 and 2, and since the integrals over $U_1$, $V_1$ and the
rows $i>s$ contribute constants,
\[
V(\varepsilon^2)\asymp\int_{\Omega}\prod_i\sigma_i^d\prod_{i<j}(\sigma_i^2-\sigma_j^2)
\prod_i\min(1,\varepsilon/\sigma_i)^m\,d\sigma,
\]
where $\Omega=\{R\ge\sigma_1\ge\dots\ge\sigma_s\ge0\}$ for some $R>0$; we take $R\ge1$. Put
$\sigma_i=\varepsilon^{u_i}$, so that $d\sigma_i=\tau\sigma_i\,du_i$ and
$\min(1,\varepsilon/\sigma_i)=\varepsilon^{\max(0,1-u_i)}$, and reindex $x_j=u_{s+1-j}$, so that
$x_1\ge\dots\ge x_s$. Write
\[
\Phi(x)=\sum_jx_jw_j+m\sum_j\max(0,1-x_j),\qquad
\mathcal K=\{x_1\ge\dots\ge x_s\ge0\}.
\]
Note that $\Phi(x+t)\le\Phi(x)+\sum_jw_jt_j$ and $\Phi(x-t)\le\Phi(x)+\sum_j(w_j+m)t_j$
for $t\ge0$.

\emph{Upper bound.} For $i<j$, $\sigma_i^2-\sigma_j^2\le\sigma_i^2$, so the integrand is
at most $\prod_i\sigma_i^{d+2(s-i)}\min(1,\varepsilon/\sigma_i)^m$. In the new
coordinates this, times $d\sigma$, is $\tau^se^{-\tau\Phi(x)}dx$: the exponent of
$\varepsilon$ on $x_j$ is $d$ from $\sigma^d$, $1$ from $d\sigma$, and $2(j-1)$ from the
Vandermonde bound, which is $w_j$. The constraint $\sigma_1\le R$ becomes
$x_s\ge-\kappa/\tau$ with $\kappa=\log R$. Translating by $\kappa/\tau$ in each coordinate
changes $\Phi$ by at most $\kappa\sum_j(w_j+m)/\tau$, hence the integral by a bounded
factor, so $V(\varepsilon^2)\lesssim\tau^s\int_{\mathcal K}e^{-\tau\Phi}dx$.

\emph{Lower bound.} Restrict to the region where $\sigma_1\le1$ and
$\sigma_i\ge2\sigma_{i+1}$ for all $i$. There $\sigma_i^2-\sigma_j^2\ge\frac34\sigma_i^2$
for $i<j$, so the integrand is at least a constant times the bound above. In the new
coordinates the region is $\{x_j-x_{j+1}\ge\beta/\tau\ (j<s),\ x_s\ge0\}$ with
$\beta=\log2$, and it contains $\mathcal K+(\beta/\tau)\zeta$ for $\zeta=(s-1,s-2,\dots,0)$.
Since $\Phi(x+(\beta/\tau)\zeta)\le\Phi(x)+\beta\sum_jw_j\zeta_j/\tau$, the integral over the
translate is at least a constant times $\int_{\mathcal K}e^{-\tau\Phi}dx$. Hence
\[
V(\varepsilon^2)\asymp\tau^s\int_{\mathcal K}e^{-\tau\Phi(x)}\,dx .
\]

\emph{Step 4.} $\Phi$ is convex and piecewise linear on $\mathcal K$. On $P_1$ it equals
$F_1$, so by \eqref{eq:Fbary} $\Phi=\sum_ky_kg(k)$ there. For $x\in\mathcal K$ let
$\bar x=\min(x,1)$ coordinatewise; then $\bar x\in P_1$ and
$\Phi(x)-\Phi(\bar x)=\sum_jw_j\max(0,x_j-1)\ge0$, with equality only if $x=\bar x$. So
$\min_{\mathcal K}\Phi=g^*$, and the minimizing set is the face
$F^*=\operatorname{conv}\{v_k:g(k)=g^*\}$ of $P_1$, of dimension $\theta-1$. Lemma~\ref{lem:laplace}
below, with $e=\theta-1$, gives
\[
V(\varepsilon^2)\asymp\tau^s\,\varepsilon^{g^*}\,\tau^{-(s-\theta+1)}
=\varepsilon^{g^*}\tau^{\theta-1}.
\]
In terms of $\delta$, $V(\delta)\asymp\delta^{g^*/2}(\log1/\delta)^{\theta-1}$.
\end{proof}

\begin{lemma}\label{lem:laplace}
Let $\mathcal K\subset\RR^s$ be a full-dimensional polyhedral cone and $\Phi$ a convex
piecewise linear function on $\mathcal K$ whose minimum $\Phi^*$ is attained exactly on a
compact face $F^*$ of a polytope contained in $\mathcal K$, of dimension $e$. Then
\[
\int_{\mathcal K}e^{-\tau\Phi(x)}\,dx\asymp e^{-\tau\Phi^*}\tau^{-(s-e)}\qquad(\tau\to\infty).
\]
\end{lemma}

\begin{proof}
Let $\Psi=\Phi-\Phi^*$ and $D(x)=\operatorname{dist}(x,F^*)$. Since $\Psi$ is piecewise
linear it is Lipschitz, and it vanishes on $F^*$, so $\Psi\le c_2D$. For the lower bound,
extend $\Psi$ by $\widetilde\Psi=\Psi$ on $\mathcal K$ and $\widetilde\Psi=+\infty$
outside $\mathcal K$. Since $\mathcal K$ is polyhedral and $\Psi$ is convex piecewise
linear, $\widetilde\Psi$ is a proper polyhedral convex function with minimizer set $F^*$.
By \cite[Cor.~3.6]{BF93} it has weak sharp minima: there is $c_1>0$ with
$\Psi(x)\ge c_1D(x)$ for $x\in\mathcal K$. Let $v(\rho)=\vol\{x\in\mathcal K:D(x)\le\rho\}$. Since $F^*$ is a compact
polytope of dimension $e$, $v(\rho)\le C\rho^{s-e}$ for $\rho\le1$ and $v(\rho)\le
C\rho^s$ for $\rho\ge1$. For the lower bound on $v$, let $x_0$ be a relative
interior point of $F^*$ and $T$ the tangent cone of $\mathcal K$ at $x_0$. Since
$\mathcal K$ is polyhedral, $x_0+T$ agrees with $\mathcal K$ near $x_0$. Since $x_0$ is
in the relative interior of $F^*\subset\mathcal K$, $T$ contains the linear span $E$ of
$F^*-x_0$, so $T=E+(T\cap E^\perp)$; and since $\mathcal K$ is full-dimensional, so is
$T$, hence $T\cap E^\perp$ is a full-dimensional cone in $E^\perp$. So near $x_0$,
$\mathcal K$ contains $\{x_0+y+z: y\in E,\ |y|\le\rho_1,\ z\in T\cap E^\perp,\ |z|\le\rho\}$
for small $\rho_1$ and $\rho\le\rho_1$, all of whose points lie within $\rho$ of $F^*$ once
$\rho_1$ is small enough that $x_0+y\in F^*$. Its volume is of order $\rho^{s-e}$, so
$v(\rho)\ge c\rho^{s-e}$ for $\rho\le1$. Then
$\int_{\mathcal K}e^{-\tau cD}=\int_0^\infty\tau c\,e^{-\tau c\rho}v(\rho)\,d\rho\asymp
\tau^{-(s-e)}$ for $c=c_1,c_2$.
\end{proof}

\begin{proof}[Proof of Theorem~A]
By Corollary~\ref{cor:reduction} at $a=b=r$, $2\lambda=r(N+M-r)+\mathrm{RLCT}_\RR(\fb)$
with $(m,n,h)=(M',N',H')$, and the multiplicities agree. By Proposition~\ref{prop:real},
$\mathrm{RLCT}_\RR(\fb)=g^*$ with multiplicity $\theta$. Proposition~\ref{prop:aw}
identifies the result with \cite{AW05}.
\end{proof}

\begin{proof}[Proof of Theorem~A$'$]
Apply Corollary~\ref{cor:reduction} and Proposition~\ref{prop:real} with
$(m,n,h)=(M-a,N-b,H-a-b+r)$. The rank of the Hessian is $c=NM-(N-b)(M-a)$ by the remark
after Lemma~\ref{lem:reduction}.

It remains to show that the minimum over the true set is attained at $a=b=r$. The
admissible pairs are those with $r\le a\le\min(M,H)$, $r\le b\le\min(N,H)$ and
$a+b\le H+r$. Put
\[
L(a,b)=NM-(N-b)(M-a)+g^*(M-a,\,N-b,\,H-a-b+r).
\]
Suppose $(a,b)$ and $(a+1,b)$ are admissible, and write $m=M-a$, $n=N-b$,
$h=H-a-b+r$, so that $m,h\ge1$. Then
\[
L(a+1,b)-L(a,b)=n+g^*(m-1,n,h-1)-g^*(m,n,h).
\]
Let $(\alpha,\beta)$ attain $g^*(m-1,n,h-1)$ in Lemma~\ref{lem:strata}. Then
$(\alpha+1,\beta)$ is admissible for $(m,n,h)$, and a direct expansion gives
\[
\kappa(\alpha+1,\beta;m,n,h)-\kappa(\alpha,\beta;m-1,n,h-1)=n .
\]
Hence $g^*(m,n,h)\le g^*(m-1,n,h-1)+n$, and $L(a+1,b)\ge L(a,b)$. Transposition
$(A,B)\mapsto(B^T,A^T)$ exchanges the roles of $(M,a)$ and $(N,b)$ and leaves $L$
unchanged, since $g^*(m,n,h)=g^*(n,m,h)$ by Lemma~\ref{lem:strata}; so also
$L(a,b+1)\ge L(a,b)$. Every admissible $(a,b)$ is joined to $(r,r)$ by the admissible
path through $(a',r)$, $r\le a'\le a$, followed by $(a,b')$, $r\le b'\le b$, so
$L(a,b)\ge L(r,r)$. (The same inequality is formalized as \texttt{localTwoLambda\_ge}.)
\end{proof}

\begin{remark}
The arc computation and the real computation minimize the same function. The Smith
exponents of an arc of matrices play the role of the logarithms of the singular values,
and in both cases the cost is linear on the simplex $P_1$ with vertex values $g(k)$. The
parity case of \cite{AW05} is the case in which the minimizing face of $P_1$ is an edge
rather than a vertex; the multiplicity is one more than the dimension of that face, and
the number of top-dimensional components of $\Cont^{\ge p}$ is the number of lattice
points of $p$ times that face.
\end{remark}

\section{Tangent excess and the Hessian}\label{sec:excess}

\begin{proof}[Proof of Corollary~B$'$]
Let $w\in Z_C$ with ranks $(a,b)$ and $c=NM-(N-b)(M-a)$. By Lemma~\ref{lem:reduction},
near $w$ the set $Z_C$ is isomorphic, by a real analytic change of coordinates, to the
product of a smooth germ of codimension $c$ with the variety of complexes
$Z^\circ=\{B^\circ A^\circ=0\}$ at its origin. Every component of $Z^\circ$ passes through
the origin, because $Z^\circ$ is a cone. So $\codim_wZ_C=c+\codim Z^\circ$, and
$\codim Z^\circ=g^*(M-a,N-b,H^\circ)$ by Theorem~B. Here codimensions may be taken over
$\RR$ or $\CC$: each set $Z_{\alpha,\beta}$ of Lemma~\ref{lem:strata} is defined over $\RR$,
its real points form a smooth manifold of the same codimension, and they are dense in it.
By Theorem~A$'$, $c+g^*(M-a,N-b,H^\circ)=2\lambda(w)$.

For the last statement, every component of $Z_C$ contains points $w$ at which
$\codim_wZ_C$ is the codimension of that component, so
$\min_{w\in Z_C}\codim_wZ_C=\codim Z_C$. By Theorem~A$'$ the minimum of $\lambda(w)$ is
attained at the minimum-norm points.
\end{proof}

\begin{proof}[Proof of Proposition~C]
Let $w\in Z_C$ with ranks $(a,b)$. In the coordinates of Lemma~\ref{lem:reduction}, the
Zariski tangent space of the scheme defined by the entries of $BA-C$ is the kernel of the
Jacobian, of codimension $c=NM-(N-b)(M-a)$, and $\codim_wZ_C=2\lambda(w)$ by
Corollary~B$'$. Hence
\[
2\lambda(w)-\rank\nabla^2K(w) = \codim_wZ_C-\codim T_wZ_C = \dim T_wZ_C-\dim_wZ_C .
\]
At $a=b=r$ the right-hand side is $g^*(M',N',H')$. If $N'+H'\le M'$, the minimizer is
$k=s$ and $g(s)=s^2+sd=N'H'$.
\end{proof}

The minimum-norm point is where the components of $Z_C$ meet. In the reduced
coordinates, a component is the closure of $\{\rank A^\circ=\alpha,\rank B^\circ=\beta\}$
for a maximal admissible pair $(\alpha,\beta)$, and at a generic point of the component
of largest dimension the Hessian rank equals $2\lambda$. At the meeting point the tangent
space contains the tangent spaces of all components, and the Hessian, which sees only
the tangent space, undercounts.

Any quantity determined by the rank (or nullity) of the Hessian at the minimum-norm
point therefore gives $r(N+M-r)$ independently of the hidden width $H$, while
$2\lambda$ is nondecreasing in $H$. This is consistent with numerical experiments in
\cite{repo}, in which the Hessian rank, spectral dead-direction observables and the
number of components found by a parameter decomposition method, all evaluated at
minimum-norm solutions, track $r(N+M-r)$ rather than $2\lambda$.

This mechanism should be distinguished from higher-order contact, which is what happens
for symmetric factorization. Let $W\in\Mat_{n\times k}(\RR)$, let $C$ be positive
semidefinite of rank $r_0\le\min(n,k)$, and put $K(W)=\|WW^T-C\|^2$, $m=n-r_0$, $h=k-r_0$.
This shape occurs in the toy model of superposition through $W^TW$.

\begin{proposition}\label{prop:sym}
The real true set $\{WW^T=C\}$ is smooth, of dimension $\tfrac12k(k-1)-\tfrac12h(h-1)$,
and at every true parameter
\[
\lambda=\tfrac12\Bigl(r_0n-\tfrac{r_0(r_0-1)}2\Bigr)+\tfrac{mh}4,\qquad \mu=1 .
\]
The rank of the Hessian is $r_0n-r_0(r_0-1)/2$, so $2\lambda$ exceeds it by $mh/2$.
\end{proposition}

\begin{proof}
Over $\RR$, $WW^T=C$ forces $\rank W=r_0$, and $O(k)$, acting by $W\mapsto WQ$, acts
transitively on the true set: if $W_1W_1^T=W_2W_2^T$ then $W_2=W_1Q$ for some orthogonal
$Q$. So the true set is a smooth orbit, all true parameters are equivalent, and its
dimension is $\dim O(k)-\dim O(h)$. Choose bases in which $C=\operatorname{diag}(I_{r_0},0)$
and $W^*=\operatorname{diag}(I_{r_0},0)$, and write $W$ in blocks $W_{11},W_{12},W_{21},W_{22}$
of sizes $r_0\times r_0$, $r_0\times h$, $m\times r_0$, $m\times h$. The blocks of
$WW^T-C$ are
\[
W_{11}W_{11}^T+W_{12}W_{12}^T-I,\qquad W_{11}W_{21}^T+W_{12}W_{22}^T,\qquad
W_{21}W_{21}^T+W_{22}W_{22}^T .
\]
The first is symmetric, and its derivative in the symmetric part of $W_{11}$ at $W^*$ is
$2\,\mathrm{id}$, so its $r_0(r_0+1)/2$ independent entries can replace the symmetric part of
$W_{11}$ as coordinates. Put $X=W_{11}^{-1}W_{12}$. The second block is
$W_{11}y_2$ with $y_2=W_{21}^T+XW_{22}^T$, so the $r_0m$ entries of $y_2$ can replace
$W_{21}$. Substituting $W_{21}=y_2^T-W_{22}X^T$, the third block is
$W_{22}(I+X^TX)W_{22}^T$ plus terms in the ideal generated by $y_2$. With
$V=W_{22}(I+X^TX)^{1/2}$, which can replace $W_{22}$ as coordinates, it becomes $VV^T$. So the
vector of entries of $WW^T-C$ is an invertible analytic matrix times the vector
$(y_1,y_2,VV^T)$, and near $W^*$
\[
K\asymp|y|^2+\|VV^T\|^2,\qquad y\in\RR^{c},\quad c=\tfrac{r_0(r_0+1)}2+r_0m
=r_0n-\tfrac{r_0(r_0-1)}2 ,
\]
in disjoint coordinates. The remaining coordinates, the antisymmetric part of $W_{11}$
and $W_{12}$, number $\tfrac12r_0(r_0-1)+r_0h=\dim O(k)-\dim O(h)$, as they must. Since
$VV^T$ is positive semidefinite, $\|V\|^4/m\le\|VV^T\|^2\le\|V\|^4$, and
$\vol\{\|V\|^4\le\delta\}$ is of order $\delta^{mh/4}$. So $|y|^2$ contributes $c/2$ with
multiplicity $1$ and $\|VV^T\|^2$ contributes $mh/4$ with multiplicity $1$, which gives the
formula. The generators $y$ vanish to first order and the entries of $VV^T$ to second
order, so the Hessian has rank $c$.
\end{proof}

So here the true set is smooth, there is no tangent excess, and the difference between
$2\lambda$ and the Hessian rank comes from directions in which $K$ vanishes to order
four: each of the $mh$ such directions contributes $1/4$ to $\lambda$, in place of $1/2$.
The count of $1/4$ per quartic direction matches the factor analysis results of
\cite{Drt25}. A diagnostic for the gap between $2\lambda$ and the Hessian rank has to
distinguish the two mechanisms.

\section{Depth three}\label{sec:depth3}

\begin{proof}[Proof of Theorem~D]
Let $p\ge1$. Stratify jets $(A_1,A_2,A_3)\in J_{p-1}$ by the truncated Smith exponents
$\xi$ of $A_3$ and $\eta$ of $A_1$. Write $A_3=g_3D_3g_3'$ and $A_1=g_1D_1g_1'$ over $R_p$
and put $A_2'=g_3'A_2g_1$; the map $A_2\mapsto A_2'$ is a linear automorphism. Then
$A_3A_2A_1\equiv0\bmod t^p$ if and only if $D_3A_2'D_1\equiv0$, that is,
$\ord(A_2')_{ij}\ge p-\xi_i-\eta_j$ for $i\le s_3$, $j\le s_1$, with no condition on the
other entries. As in Lemma~\ref{lem:stratum}, each stratum is irreducible and locally
closed, of codimension
\begin{multline*}
\sum_{i\le s_3}\xi_i(c_3+2i-1)+\sum_{j\le s_1}\eta_j(c_1+2j-1)
+\sum_{i\le s_3,\,j\le s_1}\max(0,\,p-\xi_i-\eta_j)\\
= p\,F(\xi/p,\eta/p),
\end{multline*}
where
\[
F(x,y)=\sum_ix_i(c_3+2i-1)+\sum_jy_j(c_1+2j-1)+\sum_{i,j}\max(0,1-x_i-y_j).
\]
By Appendix~\ref{app:lp}, $F(x,y)\ge\mathcal{C}$ for all $x\in[0,1]^{s_3}$,
$y\in[0,1]^{s_1}$, with equality at the $0/1$ points $x=(1^a,0^{s_3-a})$,
$y=(1^b,0^{s_1-b})$ for the minimizing $(a,b)$, where
$F=a(c_3+a)+b(c_1+b)+(s_3-a)(s_1-b)$. Hence $\codim\Cont^{\ge p}(\mathfrak c)=p\,\mathcal{C}$
for every $p$, and $\lct(\mathfrak c)=\mathcal C$; taking $p=1$ gives
$\codim\{A_3A_2A_1=0\}=\mathcal C$.

For the real threshold, $\mathrm{RLCT}_\RR(\mathfrak c)\ge\lct(\mathfrak c)=\mathcal C$.
Conversely, let $(a,b)$ be a minimizing pair and let $S$ be the set of real triples
with $\rank A_3=s_3-a$, $\rank A_1=s_1-b$, and $A_2$ mapping $\operatorname{im}A_1$ into
$\ker A_3$. This is the real form of the stratum with $p=1$, $\xi=(1^a,0^{s_3-a})$,
$\eta=(1^b,0^{s_1-b})$. The real matrices of a fixed rank form a smooth submanifold, of
the codimension given by Appendix~\ref{app:orbit} with $\Bbbk=\RR$ and $p=1$, and over a
pair $(A_3,A_1)$ of fixed ranks the condition on $A_2$ is linear of constant rank
$(s_3-a)(s_1-b)$. So $S$ is a smooth real submanifold of codimension $\mathcal C$, the
entries of $A_3A_2A_1$ vanish on it, and since $S$ is invariant under scaling it has
points arbitrarily close to the origin. By Lemma~\ref{lem:upper},
$\mathrm{RLCT}_\RR(\mathfrak c)\le\mathcal C$. Hence
$\mathrm{RLCT}_\RR(\mathfrak c)=\mathcal C$, and $\lambda=\mathcal C/2$ by Lin's
theorem.
\end{proof}

\begin{remark}
The number $\mathcal C$ agrees with the codimension of Pepin Lehalleur and Rim\'anyi
\cite{PLR24}, computed from their quadratic integer program and from their Poincar\'e
series, on all $625$ dimension vectors in $[1,5]^4$ (Section~\ref{sec:computations}).
\end{remark}

\subsection{Multiplicity}

We do not prove a formula for the multiplicity at depth three. Numerically, with the
complete stratification used above, the number of strata of codimension $p\,\mathcal C$
grows like $p^{\theta-1}$, where $\theta$ is the pole order of Aoyagi's formula
\cite{Ao24, Ao25}: it is constant when $\theta=1$ and equals $(p+1)(p+2)/2$ when
$\theta=3$, in the cases we computed. The argument of Section~\ref{sec:real} does not
extend directly, because after fixing the outer singular value decompositions the
middle matrix is not a product of independent coordinates with respect to the relevant
strata.

Two different invariants appear in the literature under the name $\theta$: the order of
the pole in Aoyagi's formula, and the number of top-dimensional components in
\cite{PLR24}. In our computations they agree through depth three and first differ at
depth four; for example, for dimension vector $(2,2,2,2,2)$ the pole order is $5$ and
the number of components is $6$.

\subsection{Depth four and higher}

At depth $L\ge4$ the method above does not apply as stated. Matrices that are not
adjacent in the product can be put in Smith form simultaneously, which leaves
alternating products $DXDY$ with $X,Y$ generic, and the next step would require a
classification of a matrix arc relative to a lattice of the form $t^\alpha$, that is, of
double cosets for parahoric subgroups, and then a check that the resulting linear
program is still integral. We have not carried this out. The components of maximal
dimension of $\{A_L\cdots A_1=0\}$ are known at every depth \cite{KR25}; what is missing
is the count of arcs. Monomial strata, which
generalize the lace diagrams of \cite{PLR24} to arcs, attain $\mathcal C$ at every $p$
we tested, but they already miss minimizing strata at depth three, so they cannot
determine the multiplicity.

\section{Computations}\label{sec:computations}

The code for the computations below is available at \cite{repo}.

\subsection{Verification ranges}

\begin{itemize}
\item Theorem~A: the formula $r(N+M-r)+g^*$ agrees with \cite{AW05} on all
$2754$ cells with $1\le M,N\le9$ and $r\le H\le9$. The number of minimizers agrees with
the pole order of Aoyagi's formula \cite{Ao25} at depth two on the same cells, $625$ of
which have two minimizers.
\item The codimensions of the strata in Lemma~\ref{lem:stratum} agree with the rank of
the Jacobian of the jet scheme at generic points, for five shapes and $p=1,2,3$.
\item Theorem~A$'$: on all $8659$ triples (cell, $a$, $b$) with
$M,N,H\le7$, the local value at $a=b=r$ equals \cite{AW05}, the minimum over $(a,b)$ is
the global value, $\lambda(w)$ is monotone in $(a,b)$, and $2\lambda(w)$ equals the
smallest codimension of a component of $Z_C$ through $w$, computed independently from
the list of components (Corollary~B$'$). $1362$ of these points have
multiplicity two. At $280$ random singular points with $M,N,H\le4$, the Jacobian rank
equals $NM-(N-b)(M-a)$, and the smallest Hessian rank at points obtained by perturbing
$w$ and projecting back onto $Z_C$ equals $2\lambda(w)$.
\item Theorem~D: on all $625$ dimension vectors in $[1,5]^4$, $\mathcal C$
agrees with the codimension given by the quadratic integer program and the
Poincar\'e series of \cite{PLR24}, the number of minimizing pairs $(a,b)$ agrees with
their number of top-dimensional components, and the linear programming relaxation never
falls below $\mathcal C$. At depth two the corresponding comparison
holds on all $343$ dimension vectors in $[1,7]^3$.
\item Aoyagi's formula for deep linear networks, as restated in \cite{Ao25}, equals
the regular part plus $\mathcal C/2$ of \cite{PLR24} on about $6800$ cases through
depth five.
\end{itemize}

\subsection{Real and complex thresholds}

\begin{example}\label{ex:cone}
Let $K=(x^2+y^2+z^2)^2$ on $\RR^3$, with fiber ideal $\fa=(x^2+y^2+z^2)$. Then
$\lct(\fa)=1$, but the volume of $\{x^2+y^2+z^2\le\varepsilon\}$ is of order
$\varepsilon^{3/2}$, so $\mathrm{RLCT}_\RR(\fa)=3/2$ and $\lambda=3/4$. The complex threshold
is computed by the cone $x^2+y^2+z^2=0$ itself, whose only real point is the origin.
\end{example}

\begin{example}\label{ex:sym}
For the symmetric factorization of Proposition~\ref{prop:sym}, Monte Carlo estimates of
$\lambda$ agree with the formula there on six cells to within $0.03$. Over $\RR$ the
reduced zero set $\{VV^T=0\}$ is the origin, since $\operatorname{tr}(VV^T)=\|V\|^2$. Over
$\CC$ it is not: $VV^T=0$ has totally isotropic components, whose only real point is $0$.
By a Jacobian computation, in several cells, for example $(m,h)=(2,4)$, the codimension
of such a component is smaller than $mh/2$. Since the complex log canonical threshold is
at most the codimension of any component of the zero set, the complex threshold of the
ideal of entries of $VV^T$ is then strictly smaller than the real one, $mh/2$.
\end{example}

In both examples the real threshold is computed by counting real arcs, and the complex
threshold is too small.

\subsection{Hessian rank over restarts}

\begin{figure}
\centering
\includegraphics[width=\textwidth]{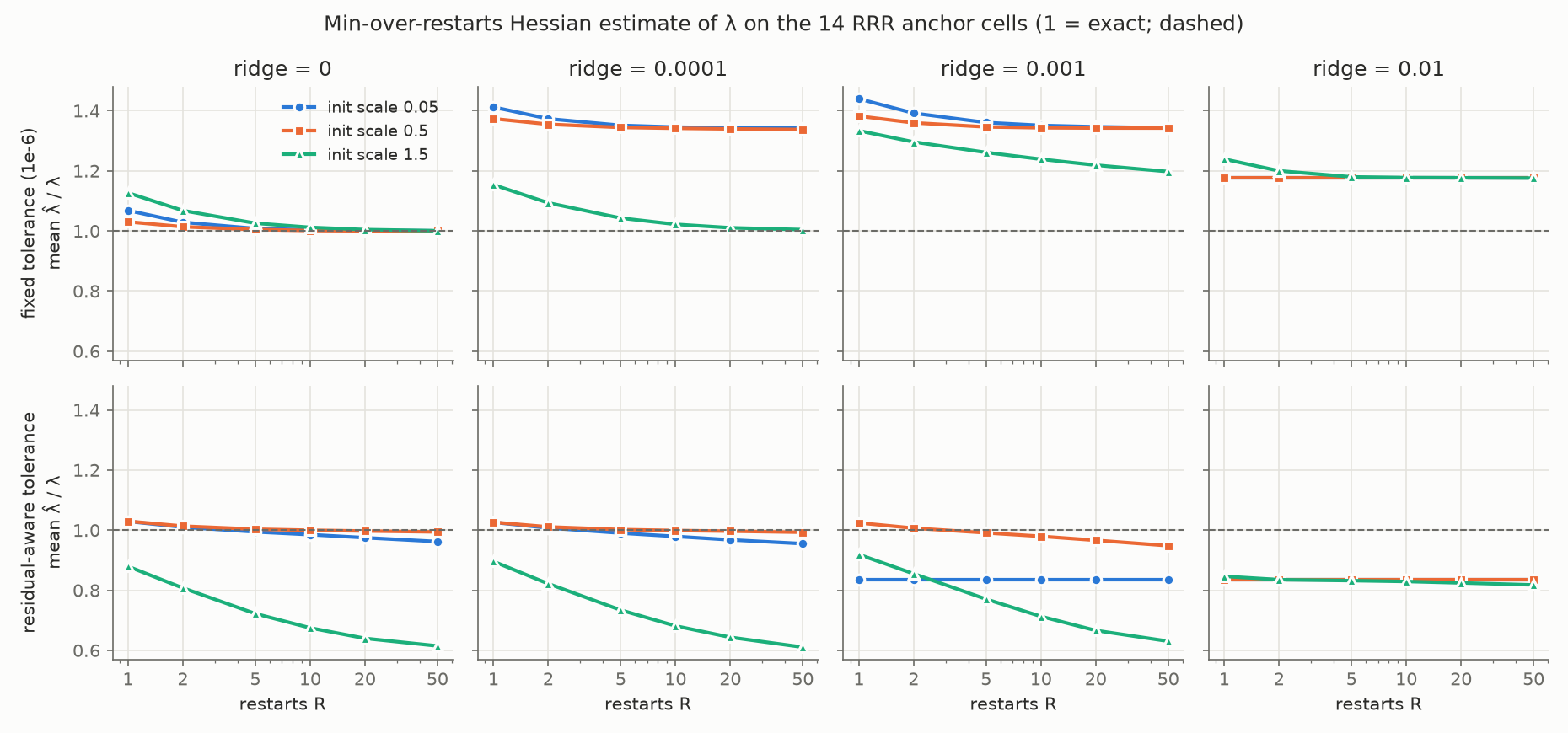}
\caption{Mean of $\hat\lambda/\lambda$ over the fourteen cells, for the minimum Hessian
rank over $R$ restarts, by weight decay and initialization scale. Top: fixed relative
rank tolerance $10^{-6}$. Bottom: eigenvalues below $4\|R\|_F$ discarded.}
\label{fig:restarts}
\end{figure}

Proposition~C suggests estimating $2\lambda$ for RRR by the smallest Hessian
rank over several training runs, since runs that reach a generic point of the largest
component of $Z_C$ read $2\lambda$ and the others read more. We tested this on the
fourteen cells $M=10$, $N=5$, $2\le H\le5$, $1\le r\le H$ with $N+H<M+r$, using
full-batch gradient descent on $K+\rho\|w\|^2$ for a fixed number of steps, with
$\rho\in\{0,10^{-4},10^{-3},10^{-2}\}$ and three initialization scales, and taking the
exact Hessian of $K$ at the final point (Figure~\ref{fig:restarts}).

\begin{itemize}
\item Without weight decay, on converged runs, a single run overestimates $\lambda$ by
3--7\% and the minimum over $10$ (respectively $20$) restarts is exact in 95--98\%
(respectively 98--100\%) of cells.
\item With weight decay, runs do not reach $Z_C$, and the residual $R=BA-C$ contributes
a term to the Hessian whose eigenvalues of size about $\|R\|$ are counted as rank by a
fixed relative tolerance; the estimate is then too large. If eigenvalues below a
multiple of $\|R\|$ are discarded, runs in which the weight decay has removed the excess
directions read the minimum-norm value $r(N+M-r)$, and the estimate is too small except
in the four cells with $H=r$.
\item On runs that have not converged, discarding small eigenvalues also removes genuine
curvature, single runs fall below $2\lambda$, and the minimum over restarts becomes
worse as the number of restarts grows.
\end{itemize}

So the estimator is reliable only when the per-run errors are one-sided, which requires
converged runs and a rank threshold between the residual and the smallest genuine
curvature. These experiments use the population loss and a linear model.

\section{Discussion}

The computation in this paper works because the contact loci of the fiber ideal of RRR
have a complete stratification by group orbits whose codimensions are linear in the
exponents, and because the resulting linear program is integral. Several questions
remain.

\begin{itemize}
\item Which varieties that are not local complete intersections have jet schemes of the
expected dimension, $\dim J_q(Y)=(q+1)\dim Y$? The variety of complexes is one example,
and the equality fails for determinantal varieties.
\item The multiplicity at depth three, and the learning coefficient at depth four and
higher by arcs.
\item Nonlinear models. Even for networks with a single hidden layer of ReLU units, the
fiber ideal is no longer polynomial, and we do not know whether a comparable
stratification exists.
\end{itemize}

\appendix

\section{Orbit codimensions of Smith strata}\label{app:orbit}

Let $\Bbbk=\CC$ or $\RR$, $R_p=\Bbbk[t]/(t^p)$, and identify $J_{p-1}(\Mat_{n\times h})$ with
$\Mat_{n\times h}(R_p)$. Let $D$ be the $n\times h$ matrix with diagonal entries
$t^{x_1},\dots,t^{x_s}$, where $p\ge x_1\ge\dots\ge x_s\ge0$ and $t^p=0$.

\begin{proposition}
The orbit of $D$ under $G=\GL_n(R_p)\times\GL_h(R_p)$, acting by $(g_1,g_2)\cdot B=g_1Bg_2^{-1}$,
has codimension $\sum_ix_i(d+2i-1)$ in $\Mat_{n\times h}(R_p)$, where $d=|n-h|$.
\end{proposition}

\begin{proof}
$G$ is a connected algebraic group and its orbits are smooth. In characteristic zero the
tangent space to the orbit at $D$ is the image of the Lie algebra
$\Mat_n(R_p)\times\Mat_h(R_p)$ under $(X,Y)\mapsto XD-DY$. The $(i,j)$ entry of $XD$ is
$X_{ij}t^{x_j}$ if $j\le s$ and $0$ otherwise, and the $(i,j)$ entry of $DY$ is
$t^{x_i}Y_{ij}$ if $i\le s$ and $0$ otherwise. Since the entries of $X$ and $Y$ are
independent, the image is the direct sum over $(i,j)$ of the ideals $I_{ij}\subset R_p$
generated by the available monomials. The codimension of $I_{ij}$ is $\min(x_i,x_j)$ if
$i,j\le s$; it is $x_j$ if $i>s$ (possible when $n>h$) and $x_i$ if $j>s$ (possible
when $h>n$). The case $i,j>s$ does not occur. Summing,
\[
\sum_{i,j\le s}\min(x_i,x_j)+d\sum_{j\le s}x_j=\sum_{j}x_j(2j-1)+d\sum_jx_j,
\]
since for decreasing $x$ the number of pairs $(i,j)$ with $\max(i,j)=j$ is $2j-1$.
\end{proof}

Since every matrix over $R_p$ is equivalent to such a $D$, the set of matrices with
truncated Smith exponents $x$ is exactly this orbit.

\section{Integrality of the depth-three program}\label{app:lp}

Let $F$ be as in the proof of Theorem~D, with weights $w_i=c_3+2i-1$ and
$w'_j=c_1+2j-1$, and $x\in[0,1]^{s_3}$, $y\in[0,1]^{s_1}$. For $t\in[0,1]$ define the
rounded points $\hat x_i(t)=\mathbf 1[x_i>t]$ and $\hat y_j(t)=\mathbf 1[y_j>1-t]$. Then
\begin{gather*}
\int_0^1\hat x_i(t)\,dt=x_i,\qquad\int_0^1\hat y_j(t)\,dt=y_j,\\
\int_0^1(1-\hat x_i(t))(1-\hat y_j(t))\,dt=\max(0,1-x_i-y_j).
\end{gather*}
For $0/1$ vectors, $\max(0,1-\hat x_i-\hat y_j)=(1-\hat x_i)(1-\hat y_j)$, so
\[
F(x,y)=\int_0^1F(\hat x(t),\hat y(t))\,dt .
\]
For $0/1$ vectors with supports $S\subseteq\{1,\dots,s_3\}$ and
$T\subseteq\{1,\dots,s_1\}$,
\begin{align*}
F(\hat x,\hat y)&=\sum_{i\in S}w_i+\sum_{j\in T}w'_j+(s_3-|S|)(s_1-|T|)\\
&\ge |S|(c_3+|S|)+|T|(c_1+|T|)+(s_3-|S|)(s_1-|T|)\ge\mathcal C,
\end{align*}
because the weights are increasing and $\sum_{i\le a}(c+2i-1)=a(c+a)$. Hence
$F\ge\mathcal C$ on $[0,1]^{s_3}\times[0,1]^{s_1}$, with equality at a $0/1$ point. The
same conclusion follows from the total unimodularity of the constraint matrix of the
associated linear program, which is a bipartite incidence matrix augmented by an
identity block. Both statements are formalized (\texttt{C\_le\_F},
\texttt{constraintMatrix\_isTotallyUnimodular}).

\section*{Acknowledgments}
This work was produced through conversations with Claude Opus 5.5. The author checked all formalizations, calculations and proofs and is responsible for the content.

\end{document}